\documentclass[11pt,reqno]{amsart}
\usepackage[T1]{fontenc}
\usepackage{lmodern,color}
\usepackage{amsmath,amssymb,amsthm}
\usepackage[dvipsnames]{xcolor}
\usepackage{microtype}
\usepackage[shortlabels]{enumitem}
\usepackage[colorlinks=true,allcolors=blue]{hyperref}
\usepackage[left=1.3in,right=1.3in,top=1.2in,bottom=1.35in]{geometry}
\usepackage{todonotes}

\usepackage{latexsym}
\usepackage{diagbox}
\usepackage{amsfonts,amssymb,amsthm,mathtools,mathrsfs}
\usepackage{array}
\usepackage{subcaption}
\usepackage{booktabs}
\usepackage{tkz-graph}
\usepackage{graphics,graphicx}
\usepackage{multirow}
\usepackage{tikz}
\usepackage{tikz-cd}
\usepackage{thmtools}
\usepackage{thm-restate}

\usetikzlibrary{matrix,arrows}
\usetikzlibrary{fit}
\usetikzlibrary{patterns}
\usepackage{bm}
\usetikzlibrary{chains,fit,shapes}
\usetikzlibrary{positioning,calc}
\usetikzlibrary{graphs}
\usetikzlibrary{arrows,decorations.markings}
\usepackage[normalem]{ulem} 
\usepackage{hyperref}
\hypersetup{
  colorlinks=true,
  linkcolor=black,
  citecolor=black,
  urlcolor=black
}

\hypersetup{
  colorlinks=true,
  linktoc=all,
  linkcolor=blue,
  citecolor=blue,
  urlcolor=blue
}

\numberwithin{equation}{section}

\newtheorem{theorem}{Theorem}[section]

\newtheorem{lemma}[theorem]{Lemma}
\newtheorem{proposition}[theorem]{Proposition}

\newtheorem{fact}[theorem]{Fact}
\newtheorem{theoremintro}{Theorem}

\theoremstyle{definition}
\newtheorem{definition}[theorem]{Definition}

\theoremstyle{remark}

\newcommand{\cl}{\operatorname{cl}}

\newcommand{\cI}{\mathcal{I}}

\newcommand{\cL}{\mathcal{L}}

\newcommand{\x}{\bm{x}}
\newcommand{\y}{\bm{y}}

\newcommand{\setm}{\setminus}
\newcommand{\SYT}{\operatorname{SYT}}

\renewcommand{\geq}{\geqslant}
\renewcommand{\ge}{\geqslant}
\renewcommand{\leq}{\leqslant}
\renewcommand{\le}{\leqslant}
\usepackage{listings}
\usepackage{xcolor}

\title[Upper bounds for Kazhdan--Lusztig and $Z$-polynomials]{Coefficient-wise upper bounds for matroid
Kazhdan--Lusztig and $Z$-polynomials}
\date{}
\keywords{Matroids, Kazhdan--Lusztig polynomials, $Z$-polynomials, Coefficient-wise inequality}

\subjclass[2020]{Primary 05B35; Secondary 05A20, 06A07}

\author[Shiqi Cao]{Shiqi Cao}
\address[Shiqi Cao]{Center for Combinatorics, LPMC, Nankai University, Tianjin 300071, P. R. China}
\email{shiqi.cao@mail.nankai.edu.cn}

\author[Jiaqiang Hu]{Jiaqiang Hu}
\address[Jiaqiang Hu]{Center for Combinatorics, LPMC, Nankai University, Tianjin 300071, P. R. China}
\email{2210472@mail.nankai.edu.cn}

\author[Ruiqi Mao]{Ruiqi Mao}
\address[Ruiqi Mao]{School of Mathematical Sciences, Dalian University of Technology, Dalian 116024, P. R. China}
\email{ruiqimao@mail.dlut.edu.cn}

\begin{document}
\begin{abstract}
Gedeon conjectured that for any matroid with fixed ground set and rank, the uniform matroid maximizes every coefficient of the
Kazhdan--Lusztig polynomial and $Z$-polynomial.
This conjecture has been proved by Ferroni, Nasr, and Vecchi for paving matroids, and later by Ferroni and Schr\"oter for coloopless matroids of corank two. 
In this paper, we prove this conjecture for all matroids using combinatorial methods.
\end{abstract}
\maketitle
\section{Introduction}

The Kazhdan--Lusztig polynomial of a matroid was introduced by Elias, Proudfoot, and Wakefield \cite{EPW16}. 
Motivated by the intersection cohomology of reciprocal planes, they imported the recurrence definition of Kazhdan--Lusztig polynomials in Coxeter groups \cite{KL79} to matroid theory.
Gao and Xie \cite{GX21} subsequently introduced inverse Kazhdan--Lusztig polynomial by convolution inversion in the incidence algebra of its lattice of flats.
The $Z$-polynomial was introduced by Proudfoot, Xu, and Young \cite{PXY18}, they also gave a new recurrence for Kazhdan--Lusztig coefficients.
These three polynomials are related through the restriction, contraction, deletion, and convolution of matroids. The definitions of these three polynomials can be found in Section \ref{S2.2}.

Recently, these three polynomials have received considerable research attention.
In particular,
Elias, Proudfoot, and Wakefield \cite{EPW16} conjectured that the coefficients of Kazhdan--Lusztig polynomials are nonnegative.
Then, Braden, Huh, Matherne, Proudfoot, and Wang \cite{BHMPW} proved the coefficients of Kazhdan--Lusztig polynomials, inverse Kazhdan--Lusztig polynomials and $Z$-polynomials are nonnegative for all matroids by Hodge theory.
For partial progress on these three polynomials we refer the reader to the references cited in \cite{FMSV24,LXY22,XZ26}.

The \textcolor{brown}{\emph{uniform matroid}} $U_{r,n}$ is the matroid on $n$ elements whose independent sets are the subsets of cardinality at most $r$.
A matroid of rank $r$ is called \textcolor{brown}{\emph{paving}} if every circuit
has cardinality at least $r$, and it is called \textcolor{brown}{\emph{sparse paving}}
if both it and its dual are paving.
Various results on these three polynomials have been obtained
for uniform, paving, and sparse paving matroids,
see for example \cite{FNV23,FV22,GLXYZ21}.

Besides the nonnegativity of the coefficients of these polynomials, determining upper bounds on the coefficients of Kazhdan--Lusztig polynomials and $Z$-polynomials of matroids of fixed ground set size and rank is also an interesting problem.
This conjecture was posed by Gedeon and stated in \cite{FMSV24}.
The conjecture states that, for any matroid $M$ of rank $r$
on $n$ elements, its Kazhdan--Lusztig polynomial $P_M(t)$ and
$Z$-polynomial $Z_M(t)$ satisfy
\begin{align*}
    P_M(t)\preceq P_{U_{r,n}}(t),
\qquad
Z_M(t)\preceq Z_{U_{r,n}}(t),
\end{align*}
where $f(t)\preceq g(t)$ means that all coefficients of $g(t)-f(t)$ are nonnegative. 

This conjecture has received considerable attention, with many special cases having been established.
Lee, Nasr, and Radcliffe \cite{LNR20} defined $\rho$-removed uniform matroids, which are obtained from uniform
matroids by removing $\rho$ pairwise disjoint bases.
They proved that $\rho$-removed uniform matroids satisfy the Kazhdan--Lusztig version of Gedeon's conjecture. 
Subsequently, they \cite{LNR21} also verified the Kazhdan--Lusztig version of Gedeon's conjecture is true for sparse paving matroids.
Later, using a different method, Ferroni and Vecchi \cite{FV22} proved that Gedeon's conjecture holds for all sparse paving matroids. 
Building on these results, Ferroni, Nasr, and Vecchi \cite{FNV23} extended the proof of Gedeon's conjecture to all paving matroids.
In 2024, Ferroni and Schr\"oter \cite{FS24} proved Gedeon's conjecture for coloopless matroids of corank two.

In this paper, we prove Gedeon's conjecture for all matroids by combinatorial methods. 
We adopt the convention in \cite{FS24} that
$P_M(t)=Z_M(t)=0$ whenever $M$ has a loop. 
Under this convention, Gedeon's conjecture is true when $M$ has a loop. 
Our main result is the following theorem.
\begin{theoremintro}
\label{thm1}
Let $M$ be a matroid of size $n$ and rank $r$, then 
\begin{align}
    P_M(t)\preceq P_{U_{r,n}}(t),\label{KL}\\
Z_M(t)\preceq Z_{U_{r,n}}(t)\label{Z}.
\end{align}
\end{theoremintro}
We use the deletion formula for Kazhdan--Lusztig polynomials established by Braden and Vysogorets \cite{BV20}, and the deletion formula for inverse Kazhdan--Lusztig polynomials established by Braden, Ferroni, Matherne, and Nepal \cite{BFMN26}.
Combining these two deletion formulas with the convolution identity with Kazhdan--Lusztig polynomials and inverse Kazhdan--Lusztig polynomials \cite{GX21}, we get some propositions. We then prove our main result by induction.

\noindent
\textbf{Organization of the paper.}
Section \ref{S2} is devoted to the introduction of some concepts and facts which will be used in subsequent sections.
Section \ref{S3} introduces the relation between Kazhdan--Lusztig polynomials and $h$-vector using Young tableaux, then constructs a family of comparison functions $A_d$ and gives a deletion--contraction formula.
Section~\ref{S4} expresses the Kazhdan--Lusztig
coefficients of general matroids in terms of polynomials $S_a(N,t)$ and establishes a deletion formula for these polynomials.
Section \ref{S5} proves the Kazhdan–Lusztig polynomial version of Theorem \ref{thm1}.
Section \ref{S6} proves the $Z$-polynomial version of Theorem \ref{thm1}.

\section{Preliminaries}\label{S2}
For general background on the notions recalled in this section, we refer to \cite{Oxl11} for matroids, to \cite{EPW16,GX21,PXY18} for Kazhdan--Lusztig, inverse Kazhdan--Lusztig, and $Z$-polynomials, and to \cite{Sta99} for Young tableaux.
\subsection{Matroids}\label{S2.1}
A matroid $M$ is an ordered pair $(E,\mathcal{I})$ consisting of a finite set $E$ and a collection $\mathcal{I}$ of subsets of $E$, which satisfies the following three properties~\cite{Oxl11}:
\begin{enumerate}
  \item $\emptyset \in \mathcal{I}$.
  \item If $A \in \mathcal{I}$ and $A' \subseteq A$, then $A' \in \mathcal{I}$.
  \item If $A_1$ and $A_2$ are in $\mathcal{I}$ and $|A_1|<|A_2|$, then there exists an element
  $e \in A_2\setminus A_1$ such that $A_1 \cup \{e\} \in \mathcal{I}$.
\end{enumerate}
The members of $\mathcal{I}$ are called the \textcolor{brown}{\emph{independent sets}} of $M$.
It is known that all maximal independent sets have the same size. 
We call a maximal independent set in $M$ a \textcolor{brown}{\emph{basis}} of $M$. 
The subsets of $E$ not in $\mathcal{I}$ are called \textcolor{brown}{\emph{dependent sets}} of $M$.
A minimal dependent set in $M$ is called a \textcolor{brown}{\emph{circuit}}.
A \textcolor{brown}{\emph{loop}} is an element $x\in E$ that is in no basis.
A \textcolor{brown}{\emph{coloop}} is an element $x\in E$ that belongs to every basis.
For $A\subseteq E$, its \textcolor{brown}{\emph{rank}} is $r_M(A)=\max\{|I|:I\subseteq A,\ I\in\mathcal I\}$.
We drop the subscript when the matroid is clear from context.
The rank of the matroid $M$ is the rank of its ground set, denoted by $r_M(E)$ or $r(M)$.
Two distinct nonloop elements $e,f \in E$ are called \textcolor{brown}{\emph{parallel}} if $r(\{e,f\})=1$.
If a matroid contains no loops and no parallel pairs, we call it a \textcolor{brown}{\emph{simple matroid}}.
For a subset $X\subseteq E$, its \textcolor{brown}{\emph{closure}} is defined as: $\cl_M(X)=\{e\in E|r(X\cup\{e\})=r(X)\}$. 
A \textcolor{brown}{\emph{flat}} is a subset $F\subseteq E$ such that $\cl_M(F)=F$. 
The flats of $M$, ordered by inclusion, form a geometric lattice, denoted by $\mathcal L(M)$.
For two matroids $M_1$, $M_2$ have disjoint ground sets, the \textcolor{brown}{\emph{direct sum}} $M_1\oplus M_2$ is a matroid whose independent sets are of the form $I_1\cup I_2,$ where $I_j$ is an independent set in $M_j$ for $j=1,2$.

Let $M=(E,\mathcal{I})$ be a matroid, 
the \textcolor{brown}{\emph{dual matroid}} of $M$ is denoted by 
$M^*=(E,\mathcal{I}^*)$, whose ground set is still $E$ and whose bases are the complements of the bases of $M$.
For a subset $A\subseteq E$, the \textcolor{brown}{\emph{restriction}} $M|A$ is the matroid with ground set $A$, and independent set $\mathcal{I}(M|A)= \{I\in\mathcal I:I\subseteq A\}$. 
The \textcolor{brown}{\emph{deletion}} $M \backslash A$ is the matroid obtained from $M$ by deleting $A$, whose ground set is $E\backslash A$ and whose independent sets are those subsets of $E\backslash A$ which are also independent in $M$.
The \textcolor{brown}{\emph{contraction}} $M/A$ is given by $M/A=(M^*\backslash A)^*$. 
For simplicity, we write $M\setminus e$ and $M/e$
for $M\setminus\{e\}$ and $M/\{e\}$, respectively.
By the rank formula for dual matroids (see \cite{Oxl11}),
the rank function of contraction satisfies
\begin{align}\label{rank_function}
r_{M/A}(X)=r_M(X\cup A)-r_M(A),
\qquad X\subseteq E\setminus A.
\end{align}
In particular,  if $e$ is a coloop of $M$, we have $M=(M\setminus e)\oplus U_{1,1}$ and $M/e=M\setminus e$.
A matroid can be determined by its ground set and rank function \cite{Oxl11}.
Then the proof of Fact \ref{f2.1} is straightforward by comparing rank functions using \eqref{rank_function}.
\begin{fact}\label{f2.1} 
Let $M=(E,\mathcal{I})$ be a matroid, and let $e\in E$.
\begin{enumerate}
\item If $A,B\subseteq E$ and $A\cap B=\varnothing$, then
\begin{align*}
(M\setminus A)\setminus B=M\setminus(A\cup B),\qquad
(M/A)/B=M/(A\cup B).
\end{align*}
\item If $A\subseteq H\subseteq E$, then
\begin{align*}
(M|H)/A=(M/A)|(H\setminus A),
\qquad
M/H=(M/A)/(H\setminus A).
\end{align*}
\item If $F\subseteq E\setminus\{e\}$, then
$(M\setminus e)/F=(M/F)\setminus e$.
\item If $e\in K\subseteq E$ and $e$ is not a coloop of $M|K$, then $(M\setminus e)/(K\setminus\{e\})=M/K$.
\end{enumerate}
\end{fact}

By the basic properties in matroid theory, we can prove some facts about flats that will be used later. 
\begin{fact}\label{fact_flat}
Let $M=(E,\mathcal{I})$ be a matroid and $H\in \mathcal{L}(M)$, then 
\begin{enumerate}
\item  For every $A\subseteq H$, $\operatorname{cl}_{M|H}(A)=\operatorname{cl}_M(A)$, then $\mathcal{L}(M|H)=\{F\in \mathcal{L}(M):F\subseteq H\}$.
\item If $B\in \mathcal{L}(M)$ and $B\subseteq H$, then the map $H\mapsto H\setminus B$ give an order-preserving bijection between $[B,E]=\{H\in\mathcal L(M):B\subseteq H\}\subseteq \mathcal{L}(M)$ with $\mathcal{L}(M/B)$, and the rank function satisfies 
\begin{align}\label{eq2.6}
r_{M/B}(H\setminus B)=r_M(H)-r_M(B).
\end{align}
In particular, $M/B$ is loopless.
\item For every $e\in E$ and any subset $X\subseteq E\setminus e$, we have 
$\cl_{M\setminus e}(X)=\cl_M(X)\setminus e$.
\end{enumerate}
\end{fact}
\begin{proof}
Restriction and deletion preserve the ranks of retained subsets.
Moreover, if $A\subseteq H$, then $\cl_M(A)\subseteq H$. 
Hence, by the definition of closure, we can prove the first one and the third one.
For the second one, \eqref{rank_function} gives $\cl_{M/B}(X)=\cl_M(X\cup B)\setminus B$ for any $X\subseteq E\setminus B$.
	It follows that the maps $H\mapsto H\setminus B$ and $J \mapsto J\cup B$ give an order-preserving bijection, where $J\in \mathcal{L}(M/B)$. 
\eqref{eq2.6} can easily be obtained from \eqref{rank_function}.
Since $B$ is a flat, we have $\cl_{M/B}(\varnothing)=\cl_M(B)\setminus B=\varnothing$, so $M/B$ is loopless.
\end{proof}
\begin{fact}\label{flat_fact_2}
    Let $M=(E,\mathcal{I})$ be a matroid. 
    \begin{enumerate}
\item If $e,f$ are parallel elements, then 
    \begin{align*}
       \phi:\mathcal{L}(M)\longrightarrow \mathcal{L}(M\setminus e),\qquad
H\longmapsto H\setminus e
    \end{align*}
is a rank-preserving lattice isomorphism.
\item If $F\in \mathcal{L}(M)$, $e\notin F$, and $F\cup\{e\}$ is not a flat, then there exists an element parallel to $e$ in $M/F$. 
\end{enumerate}
\end{fact}
\begin{proof}
 If $e,f$ are parallel elements, then every flat contains either both $e$ and $f$ or neither of them. 
 Thus $\phi$ is a rank-preserving lattice isomorphism.
 If $e\notin F$ and $F\cup\{e\}$ is not a flat, then there exists $g\in \cl_M(F\cup\{e\})\setminus(F\cup\{e\})$.
 By $F\in \mathcal{L}(M)$, $e,g$ are nonloop elements in $M/F$ and $r_{M/F}(\{e,g\})=r_M(F\cup\{e,g\})-r_M(F)=1$.
 Thus, $g$ is parallel to $e$ in $M/F$.
\end{proof}

\subsection{Kazhdan--Lusztig, inverse Kazhdan--Lusztig,
and $Z$-polynomials}\label{S2.2}
If a matroid contains a loop, we adopt the convention in \cite{FS24}. 
Its Kazhdan--Lusztig polynomial and $Z$-polynomial are all equal to zero, resulting that Gedeon's conjecture is true when $M$ has a loop. 

\noindent
\textbf{Assumption.} Throughout this paper, all matroids are assumed to be loopless unless otherwise specified.

Let $M$ be a matroid of rank $r$. 
Let $\mathcal{L}(M)$ be the lattice of all flats of $M$.
Its \textcolor{brown}{\emph{characteristic polynomial}} is defined by
$\chi_M(t):=\sum_{A\subseteq E}(-1)^{|A|}
t^{r(M)-r_M(A)}$.
We now state the two theorems that define Kazhdan--Lusztig polynomials and inverse Kazhdan--Lusztig polynomials.
\begin{theorem}[{\cite[Theorem 2.2]{EPW16}}]\label{KL_defi}
There is a unique way to assign to each loopless matroid $M$ a polynomial $P_M(t)\in\mathbb{Z}[t]$ such that the following conditions are satisfied:
\begin{enumerate}
    \item If $r(M)=0$, then $P_M(t)=1$.
    \item If $r(M)>0$, then
    $\deg P_M(t)<\frac{1}{2}r(M) $.
    \item For every $M$,
    \begin{align*}
t^{r(M)}P_M(t^{-1})
=\sum_{F\in\mathcal{L}(M)}
\chi_{M|F}(t)\,P_{M/F}(t).
    \end{align*}    
\end{enumerate}
\end{theorem}

\begin{theorem}[{\cite[Theorem 1.2]{GX21}}]\label{inKL_defi}
    There is a unique way to assign to each loopless matroid $M$
an element $Q_M(t)\in\mathbb{Z}[t]$ such that the following
conditions are satisfied:
\begin{enumerate}
    \item If $r(M)=0$, then $Q_M(t)=1$.
    \item If $r(M)>0$, then
    $\deg Q_M(t)<\frac{1}{2}r(M)$.
    \item For every such matroid $M$, we have
    \begin{align*}
        t^{r(M)}(-1)^{r(M)}Q_M(t^{-1})
        =\sum_{F\in\mathcal{L}(M)}
        (-1)^{r_M(F)}Q_{M|F}(t)\,
        t^{r(M)-r_M(F)}\chi_{M/F}(t^{-1}).    
\end{align*}
\end{enumerate}
\end{theorem}

The polynomial $P_M(t)$ is called the
\textcolor{brown}{\emph{Kazhdan--Lusztig polynomial}} and $Q_M(t)$ is called the
\textcolor{brown}{\emph{inverse Kazhdan--Lusztig polynomial}} of $M$.
Proudfoot, Xu, and Young \cite{PXY18} defined the \textcolor{brown}{\emph{$Z$-polynomial}} of $M$
\begin{align}\label{def:Z-polynomial}
    Z_M(t)=\sum_{F\in \mathcal{L}(M)}t^{r_M(F)}P_{M/F}(t).
\end{align}
We set $p_i(M)=[t^i]P_M(t)$ and $q_i(M)=[t^i]Q_M(t)$. 
For the empty matroid, its Kazhdan--Lusztig polynomial and inverse Kazhdan--Lusztig polynomial are equal to $1$.
By \cite[Proposition~2.11]{EPW16}, we know that the constant term of  Kazhdan--Lusztig polynomial of a matroid is equal to $1$.

For two matroids, if there exists a rank-preserving lattice isomorphism between them, by Theorem \ref{KL_defi} and Theorem \ref{inKL_defi} , they have the same Kazhdan--Lusztig polynomial and inverse Kazhdan--Lusztig polynomial. 
By Fact \ref{flat_fact_2}(1) deleting a nonloop element with a parallel edge also preserves these two polynomials.
Let $N_1$ and $N_2$ be two matroids, we have $P_{N_1\oplus N_2}(t)=P_{N_1}(t)P_{N_2}(t)$ and $Q_{N_1\oplus N_2}(t)=Q_{N_1}(t)Q_{N_2}(t)$.
The first formula comes from \cite[Proposition 2.7]{EPW16} and the second formula comes from \cite[Lemma~3.1]{GX21}.
In particular, $P_{U_{1,1}}(t)=Q_{U_{1,1}}(t)=1$, so adding a coloop to a matroid  preserves its Kazhdan--Lusztig polynomial and inverse Kazhdan--Lusztig polynomial.

The Kazhdan--Lusztig polynomial and inverse Kazhdan--Lusztig polynomial have deletion formula. 
Let $N$ be a matroid of rank $d$, and
\begin{align*}
\tau(N)=
\begin{cases}
p_{(d-1)/2}(N),& d\text{ is  odd},\\
0,& d\text{ is even}.
\end{cases}
\end{align*}

\begin{theorem}[{\cite[Theorem 2.8]{BV20}}]\label{KL_dele}
Suppose that $N=(E,\mathcal{I})$ is a simple matroid of rank $d$ and $e\in E$ is not a coloop.
Then
\begin{align*}
P_N(t)
=P_{N\setminus e}(t)-tP_{N/e}(t)
+\sum_{F\in\mathcal F_e(N)}
\tau\bigl(N/(F\cup\{e\})\bigr)
t^{(d-\operatorname{rk}_N(F))/2}P_{N|F}(t),
\end{align*}
where $\mathcal F_e(N)=\{F\in\mathcal L(N):e\notin F,\ F\cup\{e\}\in\mathcal L(N)\}$.
\end{theorem}
\begin{theorem}[{\cite[Theorem 1.4]{BFMN26}}]\label{invKL_dele}
Suppose that $N$ is a matroid and $e\in E(N)$ is not a coloop.
Then
\begin{align*}
Q_N(t)
=Q_{N\setminus e}(t)+(1+t)Q_{N/e}(t)-\sum_{H\in\mathcal G_e(N)}
\tau\bigl((N|H)/e\bigr)
t^{\operatorname{rk}_N(H)/2}Q_{N/H}(t),
\end{align*}
where $\mathcal G_e(N)
=\{H\in\mathcal L(N):
e\in H,\ H\setminus\{e\}\notin\mathcal L(N)\}$.
\end{theorem}

\subsection{Young tableaux}
A \textcolor{brown}{\emph{partition}} of a positive integer $s$ is a sequence $\lambda=(\lambda_1,\ldots,\lambda_\ell)$ of positive integers
satisfying $\lambda_1\geq\lambda_2\geq\cdots\geq\lambda_\ell>0$ and
$\sum_{i=1}^{\ell}\lambda_i=s$.
For a partition $\lambda=(\lambda_1,\ldots,\lambda_\ell)$, the \textcolor{brown}{\emph{Young diagram}} of $\lambda$ consists of $\ell$ left-justified rows of lengths $\lambda_1,\ldots,\lambda_\ell$ from top to bottom.
For two partitions $\mu\subseteq\lambda$, the \textcolor{brown}{\emph{skew Young diagram}} $\lambda/\mu$ is obtained by removing the Young diagram of $\mu$ from that of $\lambda$.
A \textcolor{brown}{\emph{standard Young tableau}} of a (possibly skew) shape with $s$ cells is a filling of the diagram with $1,2,\ldots,s$, each used exactly once,  such that the entries strictly increase from left to right along rows and from top to bottom along columns.
We denote the set of standard Young tableaux of shape $\theta$ by $\SYT(\theta)$.

\section{Matroid $h$-vectors and comparison functions}\label{S3}
	
Let $M=(E,\cI)$ be a matroid of size $n$ and rank $r$. 
We aim at proving $p_i(M)\leq p_i(U_{r,n})$.
Since $p_0(M)=1$ and $\deg P_M(t)<r/2$ for $r>0$, it suffices to consider
\begin{align*}
	r\geq 3,\qquad 1\leq i<\frac{r}{2}.
\end{align*}
Throughout the proof, we fix $r$ and $i$.
In the definitions and results about $h$-vectors and
the functions $A_d$ below, we allow the matroid $N$ to have loops.

\subsection{The $h$-vector of matroids} 
The independence complex of a matroid $N$ of rank $d$ is the simplicial complex whose faces are the independent sets of $N$. 
Let $I_k(N)$ be the number of independent sets of $N$ of cardinality $k$. 
The $h$-vector $(h_0(N),h_1(N),\ldots,h_d(N))$ of the independence complex of $N$ is defined by
\begin{align*}
	h_N(u):=\sum_{k=0}^{d} I_k(N)u^k(1-u)^{d-k}
		=\sum_{j=0}^{d}h_j(N)u^j.
\end{align*}
In particular, $h_0(N)=1$. 
We use the convention that $h_j(N)=0$ for $j<0$ or $j>d$. 
If $e$ is neither a loop nor a coloop of $N$, then
by \cite[Theorem~3.3(c)]{Swa05}, we have
\begin{align}\label{eq:h-deletion}
h_N(u)=h_{N\setminus e}(u)+u h_{N/e}(u).
\end{align}
	
The upper bound for the $h$-vector in the following lemma follows from Liu and Mason \cite[Proposition~5.2]{LM25}.
The explicit formula for the $h$-vector of a uniform matroid is a special case of the result of Merino, Noble, Ram\'{i}rez-Ib\'{a}\~{n}ez, and Villarroel-Flores \cite[Proposition~3.1]{MNRV12} for paving matroids. 
We restate their result in the following lemma.
	
\begin{lemma}\label{lem:h-vector}
	Let $N$ be a matroid of rank $d$ on a ground set of size $m$, possibly with loops. 
	Then the following hold:
	\begin{enumerate}
		\item For $0\leq j\leq d$, we have $0\leq h_j(N)\leq h_j(U_{d,m})$.
		
		\item If $m>d$, then
		\begin{align}\label{eq:h-uniform}
			h_j(U_{d,m})=\binom{m-d+j-1}{j},
			\qquad 0\leq j\leq d.
		\end{align}
		If $m=d$, then $h_{U_{d,d}}(u)=1$.
	\end{enumerate}
\end{lemma}

\subsection{Kazhdan--Lusztig coefficients of uniform matroids}
We next recall a combinatorial interpretation of the Kazhdan--Lusztig coefficients of uniform matroids in terms of standard Young tableaux.
The result of Lee, Nasr, and Radcliffe \cite[Theorem~2]{LNR20} will be used. 
By \cite[Lemma~5]{LNR20}, this result can be restated as follows. 
	\begin{lemma}[{\cite[Theorem~2]{LNR20}}]\label{lem:uniform-skew-tableau}
		For $n>r$ and $1\leq i<r/2$, let
			\begin{align*}
				\theta=\big((i+1)^{n-r+1},1^{r-2i-1}\big)/(i^{n-r-1}).
			\end{align*}
		Then $p_i(U_{r,n})=|\SYT(\theta)|$.
	\end{lemma}

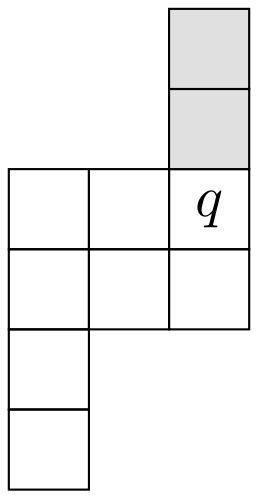
\begin{figure}[htbp]
		\centering
		\begin{tikzpicture}[x=0.53cm,y=0.53cm]
			\foreach \x in {0,1,2}{
				\draw (\x,0) rectangle ++(1,1);
				\draw (\x,-1) rectangle ++(1,1);
			}
			
			\foreach \y in {-2,-3}{
				\draw (0,\y) rectangle ++(1,1);
			}
			
			\foreach \y in {1,2}{
				\draw[fill=black!12]
				(2,\y) rectangle ++(1,1);
			}
			
			\node at (2.5,0.5) {$q$};
		\end{tikzpicture}
		\caption{The decomposition of $\theta$ for
			$r=7$, $i=2$, and $n=10$.}
		\label{fig:skew-decomposition}
	\end{figure}

The skew shape in Lemma~\ref{lem:uniform-skew-tableau} has a useful decomposition. 
Let $\lambda=(i+1,i+1,1^{r-2i-1}),$ and let $q$ be the rightmost cell in the first row of $\lambda$. 
The skew diagram $\theta$ can be obtained by adding a column of $n-r-1$ cells directly above $q$. 
In particular, $\lambda$ has $r+1$ cells, independently of $n$. 
Figure~\ref{fig:skew-decomposition} illustrates this decomposition.
	
For each integer $j$, we define
\begin{align*}
	H_j=|\{T\in\SYT(\lambda):T(q)=j+1\}|.
\end{align*}
Since there are $i$ cells to the left of $q$ and a cell below it, we have $i+1\leq T(q)\leq r$ for every $T\in\SYT(\lambda)$.
Thus $H_j=0$ unless $i\leq j\leq r-1$.
Note that $H_j$ depends only on $r$ and $i$.
	
\begin{proposition}\label{prop:uniform-h-expansion}
	For every $n\geq r$, we have
		\begin{align}\label{eq:uniform-h-expansion}
			p_i(U_{r,n})=\sum_{j=0}^{r-1} H_jh_j(U_{r,n}).
		\end{align}
\end{proposition}
	
\begin{proof}
	Suppose first that $n>r$. 
	By Lemma~\ref{lem:uniform-skew-tableau}, it suffices to count the standard Young tableaux of shape $\theta$. 
	To this end, we construct a surjection
	    \begin{align*}
	    	\varphi:\SYT(\theta)\longrightarrow\SYT(\lambda)
	    \end{align*}
	and count the number of preimages of each tableau in $\SYT(\lambda)$.

	For $S\in\SYT(\theta)$, remove the $n-r-1$ cells above $q$ and standardize the remaining entries, that is, relabel them by $1,2,\ldots,r+1$ while preserving their relative order. 
    We define $\varphi(S)$ to be the resulting tableau.
    It is easy to check that $\varphi$ is surjective.
		
	Fix $T\in\SYT(\lambda)$ with $T(q)=j+1$.
	For any $S\in\varphi^{-1}(T)$, there are exactly $j$ entries in the cells of $\lambda$ and $n-r-1$ entries in the additional cells that are smaller than $S(q)$. 
	Since the entries of $S$ are $1,2,\ldots,n$, each occurring exactly once, we have $S(q)=j+(n-r-1)+1=n-r+j.$
	Choose $j$ numbers from $\{1,2,\ldots,n-r+j-1\}$ and fill the corresponding cells of $\lambda$ in the order determined by $T$.
	The remaining $n-r-1$ numbers are placed in the additional cells in increasing order from top to bottom. 
	The entries larger than $S(q)$ are uniquely determined by $T$.
	Each such choice gives a unique standard Young tableau of shape $\theta$ in $\varphi^{-1}(T)$. 
	Therefore, by \eqref{eq:h-uniform}, we have
	\begin{align*}
		|\varphi^{-1}(T)|=\binom{n-r+j-1}{j}=h_j(U_{r,n}).
	\end{align*}	
    By the definition of $H_j$, we obtain
		\begin{align*}
			p_i(U_{r,n})
			=|\SYT(\theta)|
			=\sum_{T\in\SYT(\lambda)}|\varphi^{-1}(T)|=\sum_{j=0}^{r-1}H_jh_j(U_{r,n}).
		\end{align*}
    When $n=r$, we have $P_{U_{r,r}}(t)=h_{U_{r,r}}(u)=1$.
    Thus the right-hand side of \eqref{eq:uniform-h-expansion} reduces to $H_0=0$. 
    Since $i\geq 1$, both sides are zero.
	\end{proof}

\subsection{The functions $A_d$ on matroids}

Since $H_j\geq 0$, Lemma~\ref{lem:h-vector} and Proposition~\ref{prop:uniform-h-expansion} imply that
\begin{align*}
	\sum_{j=0}^{r-1}H_jh_j(M)
	\leq\sum_{j=0}^{r-1}H_jh_j(U_{r,n})
	=p_i(U_{r,n}).
\end{align*}
It suffices to prove the following inequality:
	\begin{align*}
		p_i(M)\leq\sum_{j=0}^{r-1}H_jh_j(M).
	\end{align*}
We prove this inequality by induction.
Suppose that $e\in E(M)$ is neither a loop nor a coloop.
Applying \eqref{eq:h-deletion} to the right-hand side, we obtain
	\begin{align*}
		\sum_{j=0}^{r-1}H_jh_j(M)-\sum_{j=0}^{r-1}H_jh_j(M\setm e)
		=\sum_{j=1}^{r-1}H_jh_{j-1}(M/e)
		=\sum_{j=0}^{r-2}H_{j+1}h_j(M/e).
	\end{align*}
To put the above identity in a form suitable for induction, we define
	\begin{align}\label{eq:Ad}
		A_d(N):=\sum_{j=0}^{d-1}H_{j+r-d}h_j(N)
	\end{align}
for any matroid $N$ of rank $d$ with $1\leq d\leq r$.	
\begin{lemma}\label{lem:Ad-deletion}
	Let $N$ be a matroid of rank $d$, where $2\leq d\leq r$. 
	If $e$ is neither a loop nor a coloop of $N$, then
		\begin{align*}
			A_d(N)-A_d(N\setm e)=A_{d-1}(N/e).
		\end{align*}
	Moreover, $A_d(N)\geq 0$ and $A_d(N\setm e)\leq A_d(N)$.
	\end{lemma}
	
\begin{proof}
	Using \eqref{eq:h-deletion}, we obtain
		\begin{align*}
			A_d(N)-A_d(N\setm e)
			=\sum_{j=1}^{d-1}H_{j+r-d}h_{j-1}(N/e)
			=\sum_{j=0}^{d-2}H_{j+r-(d-1)}h_j(N/e)
			=A_{d-1}(N/e).
		\end{align*}
	Since $H_j,h_j(N)\geq 0$, we have $A_d(N)\geq 0$. 
	Hence $A_d(N\setm e)=A_d(N)-A_{d-1}(N/e)\leq A_d(N)$.
\end{proof}
	
It remains to prove that $p_i(M)\leq A_r(M)$.
In the next section, we express $p_i(M)$ in terms of a family of polynomials and establish a deletion formula for these polynomials.

	\section{$S_a$ polynomials and their properties}  \label{S4}

Let $N$ be a matroid of rank $d$, where $1\leq d\leq r$.
Recall the convolution identity for the inverse Kazhdan--Lusztig polynomial~\cite[Theorem~1.3]{GX21}:
	\begin{align}\label{eq:inverse-convolution}
		\sum_{F\in\cL(N)}(-1)^{r(F)}P_{N|F}(t)Q_{N/F}(t)=0.
	\end{align}
Expanding each $P_{N|F}(t)$ and separating the term corresponding to the empty flat, we obtain
	\begin{align*}
		0=Q_N(t)+\sum_{\substack{F\in\cL(N)\\F\neq\varnothing}}
		\sum_{0\leq j<r(F)/2} (-1)^{r(F)}p_j(N|F)t^jQ_{N/F}(t).
	\end{align*}
By the definition of the inverse Kazhdan--Lusztig polynomial, we have
	\begin{align}\label{eq:Sa-degree-estimate}
		\deg\left(t^jQ_{N/F}(t)\right)
		\leq j+\frac{d-r(F)}{2}=\frac{d-(r(F)-2j)}{2},
	\end{align}
with strict inequality if $F\neq E(N)$.
	
Let $a=r(F)-2j$. 
Since $0\leq j<r(F)/2$, we have $1\leq a\leq r(F)$ and $a\equiv r(F)\pmod{2}$.
We now change the order of summation and define the following polynomials.
	
\begin{definition}\label{def:Sa}
	Let $N$ be a matroid of rank $d\geq 1$.
	For each integer $a\geq 0$, define
		\begin{align}\label{eq:Sa}
			S_a(N,t):=\sum_{\substack{F\in\cL(N)\\
					r(F)\geq a,\ r(F)\equiv a\ (\mathrm{mod}\ 2)}}
			p_{\frac{r(F)-a}{2}}(N|F)t^{\frac{r(F)-a}{2}}Q_{N/F}(t).
		\end{align}
	Set $S_{-1}(N,t)=0$. If $\mathcal{H}$ is a set of flats of $N$, then $S_a^{\mathcal{H}}$ denotes that the sum of flat in \eqref{eq:Sa} restricted to $\mathcal{H}$.
	In particular, $S_d(N,t)=1$, and $S_a(N,t)=0$ for $a>d$.
\end{definition}
\subsection{Properties of $S_a$}
Both the Kazhdan--Lusztig and inverse Kazhdan--Lusztig polynomials have nonnegative coefficients \cite{BHMPW}.
Therefore, $S_a(N,t)$ has nonnegative coefficients for $a\geq 0$. The polynomials $S_a(N,t)$ also satisfy the following properties.
\begin{lemma}\label{lem:Sa-boundary}
	Let $N$ be a matroid of rank $d\geq 1$.
	Then the following hold:
		\begin{enumerate}[\rm(i)]			
			\item
			$\displaystyle\sum_{a=0}^{d}(-1)^aS_a(N,t)=0$.
			
			\item
			For $1\leq a\leq d$, we have
			$\deg S_a(N,t)\leq(d-a)/2$.
			
			\item 
            If $e,f \in E(N)$ and they are parallel in $N$, for $0\le a\le d$
            \begin{equation}
                S_a(N,t)=S_a(N\setminus e,t)=S_a(N\setminus f,t).
            \end{equation}
            
			\item
			For every integer $0\leq j<d/2$,
			\begin{align}\label{eq:Sa-boundary}
				p_j(N)=[t^j]S_{d-2j}(N,t)
				=[t^j]\sum_{a=0}^{d-2j-1}(-1)^{a+1+d-2j}S_a(N,t).
			\end{align}
		\end{enumerate}
\end{lemma}
	
\begin{proof}
	(i) By \eqref{eq:inverse-convolution} and the definition of $S_a(N,t)$, we have
	\begin{align}\label{eq:Sa-alternating}
		0=Q_N(t)+\sum_{a=1}^{d}(-1)^aS_a(N,t)
		=\sum_{a=0}^{d}(-1)^aS_a(N,t).
	\end{align}
		
	(ii) By \eqref{eq:Sa-degree-estimate}, each nonzero summand in $S_a(N,t)$ has degree at most $(d-a)/2$.
	Hence
		$\deg S_a(N,t)\leq (d-a)/2$.

    (iii) From Fact \ref{flat_fact_2}, we know $\mathcal{L}(N)$ is isomorphic to 
    $\mathcal{L}(N \setminus e)$.
    By Theorem \ref{KL_defi} and Theorem \ref{inKL_defi}, their Kazhdan--Lusztig and inverse Kazhdan--Lusztig polynomials are the same.
    Therefore, we can infer $S_a(N,t)=S_a(N\setminus e,t)
    =S_a(N\setminus f,t).$

	(iv) By the definition of $S_{d-2j}(N,t)$ and~\eqref{eq:Sa-degree-estimate}, each nonzero summand corresponding to a proper flat has degree less than $(d-(d-2j))/2=j$.
	The summand corresponding to $F=E(N)$ is $p_j(N)t^j$.
	Hence $p_j(N)=[t^j]S_{d-2j}(N,t)$.
	By (ii), we have $[t^j]S_a(N,t)=0$ for $d-2j<a\leq d$.
	Extracting the coefficient of $t^j$ in~\eqref{eq:Sa-alternating}, we obtain
    $[t^j]\sum_{a=0}^{d-2j}(-1)^aS_a(N,t)=0$.
	Therefore,
	\begin{align*}
		p_j(N)=[t^j]\sum_{a=0}^{d-2j-1}(-1)^{a+1+d-2j}S_a(N,t).
	\end{align*}
\end{proof}

\subsection{Deletion formula of $S_a$}
Since $p_i(N)$ can be expressed in terms of $S_a(N,t)$ as above, we next establish a deletion formula for $S_a(N,t)$ under the additional assumption that $N$ is simple.
The proof uses the deletion formulas for the Kazhdan--Lusztig and inverse Kazhdan--Lusztig polynomials recalled in Section~\ref{S2.2}.

Let $C$ be a simple matroid and $e\in E(C)$ is not a coloop.
We first consider the relation between $C$ and  $C\setminus e$. By Fact \ref{fact_flat}~(3), 
\begin{equation*}
\iota:\mathcal L(C\setminus e)\longrightarrow\mathcal L(C),
\qquad F'\longmapsto\operatorname{cl}_C(F')
\end{equation*}
satisfies $\iota(F')\setminus\{e\}=F'$ and $r_C\bigl(\iota(F')\bigr)=r_{C\setminus e}(F')$.
Thus $\iota$ is an order-preserving injection and the preimage of $H\in\operatorname{im}\iota$ is $H\setminus e$.
We partition $\mathcal L(C)$ into three classes:
\begin{enumerate}
    \item flats $H$ not containing $e$;
    \item flats $H$ containing $e$ such that
    $H\setminus\{e\}\notin\mathcal L(C)$;
    \item flats $H$ containing $e$ such that
    $H\setminus\{e\}\in\mathcal L(C)$.
\end{enumerate}
By Fact \ref{fact_flat}~(3), we have $H\in\operatorname{im}\iota
\iff \operatorname{cl}_C(H\setminus\{e\})=H$.
This holds precisely for the flats in the first two classes.
Since the second class is precisely the set $\mathcal G_e(C)$ defined in Theorem~\ref{invKL_dele}, we have $\operatorname{im}\iota
=\{F\in\mathcal L(C):e\notin F\}
\sqcup\mathcal G_e(C)$.
Moreover, for any flat $H$ containing $e$, we have
\begin{align}\label{case_3}
   H\setminus\{e\}\notin\mathcal L(C)
\iff e\in\operatorname{cl}_C(H\setminus\{e\})
\iff r_C(H)=r_C(H\setminus\{e\}).
\end{align}
Hence
$\mathcal G_e(C)
=\{H\in\mathcal L(C):
e\in H,\ e\text{ is not a coloop of }C|H\}$.

The second and third classes are distinguished
by whether $H\setminus e$ is a flat of $C$.
In both cases, by Fact \ref{fact_flat}~(2), $H\setminus e$ is a flat of $C/e$.
This allows us to describe these two classes in terms of
the flats of $C/e$. By Fact \ref{fact_flat}~(2),
\begin{align*}
\pi:\{H\in\mathcal L(C):e\in H\}
\longrightarrow\mathcal L(C/e),\qquad
H\longmapsto H\setminus e
\end{align*}
is an order-preserving bijection and $r_{C/e}(H\setminus\{e\})=r_C(H)-1$.
Set $
\mathcal S=\mathcal L(C/e)\cap\mathcal L(C)$ and
$\mathcal T=\mathcal L(C/e)\setminus\mathcal L(C)$.
We know that $\pi$ is a bijection between the second class and $\mathcal T$. 
Hence $\mathcal G_e(C)=\{F\cup\{e\}:F\in\mathcal T\}$ and $\mathcal L(C)\setminus\operatorname{im}\iota=\{F\cup\{e\}:F\in\mathcal S\}$.

To apply the deletion formulas in Theorem~\ref{KL_dele}
and Theorem~\ref{invKL_dele}, we research the relation of $\mathcal S$ and $\mathcal T$ to $\mathcal F_e(C)$ and $\mathcal G_e(C)$.
By the definitions of $\mathcal F_e(C)$ and $\mathcal G_e(C)$
and the preceding discussion, we have
\begin{align}\label{eq4.7}
    \mathcal S
    &=\{F\in\mathcal L(C):
    e\notin F,\ F\cup\{e\}\in\mathcal L(C)\}
    =\mathcal F_e(C),
\end{align}
and
\begin{align*}
    \mathcal T
    &=\{H\setminus\{e\}:H\in\mathcal G_e(C)\}
    =\pi(\mathcal G_e(C)).
\end{align*}
To compare the contributions from the two deletion formulas,
we first establish two identities relating $\mathcal{F}_e$
and $\mathcal{G}_e$ under restriction and contraction.
For any $A\in \mathcal S$, we have
\begin{align}\label{eq4.8}
\mathcal G_e(C/A)
=\{B\setminus A:B\in\mathcal G_e(C),\ A\subseteq B\}.
\end{align}
Indeed, by Fact \ref{f2.1}~(1) and Fact \ref{fact_flat}~(2), for any $B\in \mathcal{L}(C)$ containing $A\cup\{e\}$,
\begin{align*}
B\setminus A\in\mathcal G_e(C/A)
\iff
(B\setminus A)\setminus\{e\}
\notin\mathcal L(C/A)\iff
B\setminus\{e\}\notin\mathcal L(C)\iff
B\in\mathcal G_e(C).
\end{align*}
For any $B\in \mathcal{G}_e(C)$, we have 
\begin{align}\label{eq4.9}
\mathcal F_e(C|B)
=\{A\in\mathcal S:A\subseteq B\}.
\end{align}
Indeed, by Fact \ref{fact_flat}~(1) and \eqref{eq4.7} 
\begin{align*}
\mathcal F_e(C|B)
={}&\{A\in\mathcal L(C|B):
e\notin A,\ A\cup\{e\}\in\mathcal L(C|B)\}\\
={}&\{A\in\mathcal L(C):
A\subseteq B,\ e\notin A,\
A\cup\{e\}\in\mathcal L(C)\}\\
={}&\{A\in\mathcal S:A\subseteq B\}.
\end{align*}
Hence \eqref{eq4.8} and \eqref{eq4.9} give us two different ways to sum over the same set of pairs of flats
$\{(A,B):A\in\mathcal S,\ B\in\mathcal G_e(C),\
A\subseteq B\}$.
Now we give the deletion formula for $S_a(C,t)$.
\begin{proposition}\label{pro:Sa-deletion}
Let $C$ be a simple matroid and $r(C)=d\geq2$.  Let $e\in E(C)$ be a nonloop. With the notation above, for any $a\geq 0$ we have
\begin{align}\label{eq:Sa-deletion}
&S_a(C,t)-S_a(C\setminus e,t)=S^{\mathcal{S}}_{a-1}(C/e,t)+(1+t)S_a^{\mathcal S}(C/e,t)-tS_{a+1}^{\mathcal T}(C/e,t)\notag\\
&=S_{a-1}(C/e,t)+(1+t)S_a(C/e,t)
-S_{a-1}^{\mathcal T}(C/e,t)
-(1+t)S_a^{\mathcal T}(C/e,t)-tS_{a+1}^{\mathcal T}(C/e,t).
\end{align}
\end{proposition}
\begin{proof}
Since $\mathcal L(C/e)=\mathcal S\sqcup\mathcal T$, we only need to prove the first equality in \eqref{eq:Sa-deletion}.
If $a=0$, we have $\emptyset\in \mathcal{S}$.
Combining this with the definition of Kazhdan--Lusztig polynomials, we have $S_0^{\mathcal S}(C/e,t)=Q_{C/e}(t)$ and $S_0^{\mathcal T}(C/e,t)=0$.
By Theorem \ref{invKL_dele}, we obtain 
\begin{align*}
&S_0(C,t)-S_0(C\setminus e,t)
=Q_C(t)-Q_{C\setminus e}(t)\\
&=(1+t)Q_{C/e}(t)
-\sum_{B\in\mathcal G_e(C)}
\tau((C|B)/e)t^{\frac{r_C(B)}2}Q_{C/B}(t).
\end{align*}
For any $B\in \mathcal{G}_e(C)$, 
by Fact \ref{f2.1}~(2) and  Fact \ref{fact_flat}~(2), we have 
\begin{align}\label{eq4.11}
(C|B)/e=(C/e)|(B\setminus\{e\}),\quad
C/B=(C/e)/(B\setminus\{e\}), \quad r_{C/e}(B\setminus\{e\})=r_C(B)-1.
\end{align}
Since $\pi$ gives a bijection between $\mathcal{G}_e(C)$ and $\mathcal{T}$, using the definition of $\tau$ and \eqref{eq4.11}, we have
\begin{align*}
&\sum_{B\in\mathcal G_e(C)}
\tau((C|B)/e)t^{\frac{r_C(B)}2}Q_{C/B}(t)\\
={}&\sum_{\substack{F\in\mathcal T\\
r_{C/e}(F)\equiv1\pmod2}}
p_{\frac{r_{C/e}(F)-1}{2}}((C/e)|F)
t^{\frac{r_{C/e}(F)+1}{2}}Q_{(C/e)/F}(t)\\
={}&tS_1^{\mathcal T}(C/e,t).
\end{align*}
Combining these identities gives $S_0(C,t)-S_0(C\setminus e,t)
=(1+t)S_0^{\mathcal S}(C/e,t)
-tS_1^{\mathcal T}(C/e,t)$. Then \eqref{eq:Sa-deletion} holds when $a=0$.

Now we consider $a\geq1$. 
Recall that $\iota$ is an order-preserving injection and its image is exactly the first and second classes of flats.
We use $\iota$ to match the terms in $S_a(C\setminus e,t)$
and $S_a(C,t)$ and consider the contribution of each of these three classes to $S_a(C,t)-S_a(C\setminus e,t)$.

\noindent
\textbf{Flats in the first class:}
Let $A\in \mathcal{L}(C)$ and $e\notin A$.
By the definitions of restriction and deletion and Fact \ref{f2.1}~(3), we have $(C\setminus e)|A=C|A$ and $(C\setminus e)/A=(C/A)\setminus e$.
Hence, when $r_C(A)\geq a$ and $r_C(A)\equiv a\pmod2$, the contribution of the flat $A$ to the left-hand side
of \eqref{eq:Sa-deletion} is
\begin{align}\label{eq4.12}
p_{\frac{r_C(A)-a}{2}}(C|A)t^{\frac{r_C(A)-a}{2}}
\left(Q_{C/A}(t)-Q_{(C/A)\setminus e}(t)\right).
\end{align}
If $A\cup\{e\}\notin \mathcal{L}(C)$, then by Fact \ref{flat_fact_2}~(1)
and~(2), we have $Q_{C/A}(t)=Q_{(C/A)\setminus e}(t)$.
Thus the expression in \eqref{eq4.12} is zero in this case.

By \eqref{eq4.7}, we only need to consider $A\in \mathcal{S}$.
Since $e$ is not a coloop of $C$, using Fact \ref{f2.1}~(3), we have $r((C/A)\setminus e)
=r((C\setminus e)/A)=r(C/A)$. 
Hence, $e$ is not a coloop of $C/A$.
Using Theorem \ref{invKL_dele}, we have 
\begin{align}\label{eq4.13}
&Q_{C/A}(t)-Q_{(C/A)\setminus e}(t)\notag\\
={}&(1+t)Q_{(C/A)/e}(t)
-\sum_{G\in\mathcal G_e(C/A)}
\tau\bigl(((C/A)|G)/e\bigr)
t^{\frac{r_{C/A}(G)}2}Q_{(C/A)/G}(t).
\end{align}
Consider the first term on the right-hand side of \eqref{eq4.13}. 
Since $A$ is a flat of $C$ and $e\notin A$, for any $X\subseteq A$, we have $r_{C/e}(X)=r_C(X\cup\{e\})-1=r_C(X)$.
This implies that $(C/e)|A=C|A$ and $r_{C/e}(A)=r_C(A)$.
By Fact \ref{f2.1}~(1), we have $(C/A)/e=(C/e)/A$.
Using these identities, substituting the first term on the right-hand side of \eqref{eq4.13} into \eqref{eq4.12} and summing over all admissible $A\in\mathcal{S}$, we have 
\begin{align}\label{eq4.14}
(1+t)\sum_{\substack{A\in\mathcal S,\,
r_C(A)\geq a,\\ r_C(A)\equiv a\pmod2}}
p_{\frac{r_C(A)-a}{2}}(C|A)
t^{\frac{r_C(A)-a}{2}}Q_{(C/A)/e}(t)
=(1+t)S_a^{\mathcal S}(C/e,t).
\end{align}

We now turn to the second term on the right-hand side of \eqref{eq4.13}. 
By \eqref{eq4.8} and Fact \ref{fact_flat}~(2), for each $G\in\mathcal G_e(C/A)$, there exists a unique $B\in\mathcal G_e(C)$ such that $A\subseteq B$ and $G=B\setminus A$.
By Fact \ref{f2.1}, we have
\begin{align*}
((C/A)|(B\setminus A))/e=(C|B)/(A\cup\{e\}),\quad
(C/A)/(B\setminus A)=C/B.
\end{align*}
Notice that $r((C|B)/(A\cup\{e\}))=r_C(B)-r_C(A)-1$.
Using the definition of $\tau$, we only need to consider $r_C(B)-r_C(A)$ is even.
Let \begin{align*}
\mathcal P_a=
\left\{
(A,B):
\begin{array}{l}
A\in\mathcal S,\ B\in\mathcal G_e(C),\
A\subseteq B,\\
r_C(A)\geq a,\\
r_C(A)\equiv r_C(B)\equiv a\pmod2
\end{array}
\right\}.    
\end{align*}
Substituting the second term on the right-hand side of \eqref{eq4.13} into \eqref{eq4.12} and summing over all admissible $A\in\mathcal{S}$,
we have
\begin{align}\label{eq4.15}
-\sum_{(A,B)\in\mathcal P_a}
p_{\frac{r_C(A)-a}{2}}(C|A)
\tau\bigl((C|B)/(A\cup\{e\})\bigr)\cdot
t^{\frac{r_C(B)-a}{2}}Q_{C/B}(t).
\end{align}
Thus the total contribution of the flats in the first class
to $S_a(C,t)-S_a(C\setminus e,t)$ is the sum of
\eqref{eq4.14} and \eqref{eq4.15}.

\noindent
\textbf{Flats in the second class:}
Let $B\in\mathcal{G}_e(C)$. Then $e$ is not a coloop of $C|B$ and $\iota^{-1}(B)=B\setminus\{e\}$.
Since $\iota$ is a rank-preserving map, $r_{C\setminus e}(B\setminus\{e\})=r_C(B)$.
Using Fact \ref{f2.1}~(4), we have $(C\setminus e)/(B\setminus\{e\})=C/B$.
In addition, $(C\setminus e)|(B\setminus\{e\})=(C|B)\setminus e$.
	Consequently, if $r_C(B)\geq a$ and $r_C(B)\equiv a\pmod2$, the contribution of the flat $B$ is 
\begin{align}\label{eq4.16}
\left(
p_{\frac{r_C(B)-a}{2}}(C|B)
-p_{\frac{r_C(B)-a}{2}}((C|B)\setminus e)
\right)\cdot
t^{\frac{r_C(B)-a}{2}}Q_{C/B}(t).
\end{align}
Since $C|B$ is a simple matroid and $e$ is not a coloop of $C|B$, Theorem \ref{KL_dele} gives 
\begin{align}\label{eq4.17}
P_{C|B}(t)-P_{(C|B)\setminus e}(t)=-tP_{(C|B)/e}(t)
+\sum_{A\in\mathcal F_e(C|B)}
\tau\bigl((C|B)/(A\cup\{e\})\bigr)
t^{\frac{r_C(B)-r_C(A)}2}P_{C|A}(t).
\end{align}
Consider the first term on the right-hand side of \eqref{eq4.17}.
When $r_C(B)\geq a+2$, 
\begin{align}
[t^{\frac{r_C(B)-a}{2}}]
\left(-tP_{(C|B)/e}(t)\right)
=-p_{\frac{r_C(B)-a-2}{2}}((C|B)/e).    
\end{align}
When $r_C(B)=a$, the corresponding coefficient is zero.
Substituting the coefficient of \(t^{\frac{r_C(B)-a}{2}}\) in the first term on the right-hand side of \eqref{eq4.17} into \eqref{eq4.16} and summing over all admissible $B\in\mathcal G_e(C)$, we find that the total contribution of this term is
\begin{align}
-\sum_{\substack{B\in\mathcal G_e(C),\,r_C(B)\geq a+2\\r_C(B)\equiv a\pmod2}}
p_{\frac{r_C(B)-a-2}{2}}((C|B)/e)
t^{\frac{r_C(B)-a}{2}}Q_{C/B}(t)=-tS_{a+1}^{\mathcal T}(C/e,t),
\end{align}
where the equality follows from \eqref{eq4.11} and the bijection $\pi$ between the second class and $\mathcal T$.
Now consider the second term on the right-hand side of \eqref{eq4.17}.
By \eqref{eq4.9}, $\mathcal F_e(C|B)=\{A\in\mathcal S:A\subseteq B\}$.
Using the definition of $\tau$, we only need to consider the case where $r_C(B)-r_C(A)$ is even.
In this case, if $r_C(A)\ge a$, then 
\begin{align*}
[t^{\frac{r_C(B)-a}{2}}]
\left(t^{\frac{r_C(B)-r_C(A)}2}P_{C|A}(t)\right)
=p_{\frac{r_C(A)-a}{2}}(C|A).
\end{align*}
If $r_C(A)<a$, the corresponding coefficient is zero.
Substituting the coefficient of \(t^{\frac{r_C(B)-a}{2}}\) in the second term on the right-hand side of
\eqref{eq4.17} into \eqref{eq4.16} and summing over all
admissible $B\in\mathcal G_e(C)$, we obtain a sum over
pairs $(A,B)$ satisfying
\begin{align*}
\begin{gathered}
A\in\mathcal S,\qquad B\in\mathcal G_e(C),\qquad
A\subseteq B,\\
r_C(A)\geq a,\qquad
r_C(A)\equiv r_C(B)\equiv a\pmod2.
\end{gathered}
\end{align*}
The total contribution of this part is 
\begin{align}
\sum_{(A,B)\in\mathcal P_a}
p_{\frac{r_C(A)-a}{2}}(C|A)
\tau\bigl((C|B)/(A\cup\{e\})\bigr)\cdot
t^{\frac{r_C(B)-a}{2}}Q_{C/B}(t).
\end{align}

\noindent
\textbf{Flats in the third class:}
Recall that $\pi$ is a bijection between the third class and $\mathcal S$. Then every flat in the third class can be uniquely written as $A\cup\{e\}$ for some $A\in\mathcal S$.
Since $A\cup\{e\}\notin \operatorname{im}\iota$, the flat in third class only contributes to $S_a(C,t)$.
By \eqref{case_3}, $e$ is a coloop of $C|(A\cup\{e\})$,
then we have $P_{C|(A\cup\{e\})}(t)
=P_{C|A}(t)
=P_{(C/e)|A}(t)$.    
On the other hand, by Fact \ref{f2.1}~(1) and Fact \ref{fact_flat}~(2), we have $C/(A\cup\{e\})=(C/e)/A$ and
$r_C(A\cup\{e\})=r_{C/e}(A)+1$.
Then the contribution of the flats in third class is 
\begin{align}
\sum_{\substack{A\in\mathcal S,
r_{C/e}(A)\geq a-1\\
r_{C/e}(A)\equiv a-1\pmod2}}
p_{\frac{r_{C/e}(A)-(a-1)}2}((C/e)|A)
\cdot
t^{\frac{r_{C/e}(A)-(a-1)}2}Q_{(C/e)/A}(t)
=S_{a-1}^{\mathcal S}(C/e,t).
\end{align}
Adding the contributions from all cases gives the desired result.
\end{proof}

\section{Upper bounds for the coefficients of Kazhdan–Lusztig polynomial}\label{S5}
\subsection{Weight stage and induction tool}
In this section, we prove the Kazhdan--Lusztig part of Theorem~\ref{thm1}.
Recall that $r\geq 3$ and $1\leq i<r/2$ are fixed.
As shown in Section~\ref{S3}, it suffices to prove that
$p_i(M)\leq A_r(M)$ for every loopless matroid $M$ of rank $r$.
Let $N$ be a loopless matroid of rank $d$, where $2\leq d\leq r$. 
By Lemma~\ref{lem:Ad-deletion}, the functions $A_d$ satisfy
the deletion--contraction recurrence
\begin{align*}
    A_d(N)-A_d(N\setminus e)=A_{d-1}(N/e)
\end{align*}
whenever $e$ is neither a loop nor a coloop of $N$.
By \eqref{eq:Sa-boundary}, if we want to prove \eqref{KL} by induction, we shall construct a family of functions in terms of $S_a(N,t)$ that satisfy a similar deletion--contraction inequality.

We define a weight stage to be a sequence $v = ( v_0(t), v_1(t),\dots)$ with finite support, where $v_a(t) \in \mathbb{Z}[t]$, 
$a\in \mathbb{Z}_{\ge0}$ and we set $v_{-1}(t)=0$.
Fix $i$, define
\begin{equation*}
    \mathcal{F}_v(N)=[t^i] \sum_{a\ge0}v_a(t)S_a(N,t).
\end{equation*}

\begin{lemma} \label{lem:Fv-deletion}
    Fix an integer $d\ge 2$ and let $v$ be a weight stage.
    For each $b\ge 1$, define
    \begin{equation}
        c_b(v)=(1+t)v_b(t)+v_{b+1}(t)+tv_{b-1}(t).
    \end{equation}
    Suppose that
    \begin{equation}\label{con:cv}
        c_b(v)\in \mathbb{Z}_{\ge 0}[t],\;\qquad \forall \;
        b\ge1.
    \end{equation}
    Then one can construct a weight stage $v'$ depending only on $v$, $d$, and $i$, such that $v'$ also satisfies $(\ref{con:cv})$, and
    \begin{equation}\label{eq:weight-stage}
        \mathcal{F}_v(C)- \mathcal{F}_v(C \setminus e) \le \mathcal{F}_{v'}(C/e)
    \end{equation}
    for every simple matroid $C$ of rank $d$ and every element $e\in E(C)$ that is not a coloop of $C$.
    Moreover, equality holds in \eqref{eq:weight-stage} whenever $C=U_{d,n}$ with $n>d$.
\end{lemma}

\begin{proof}
    Recall the equation (\ref{eq:Sa-deletion}), we have 
    \begin{align*}
    \mathcal{F}_v(C)-\mathcal{F}_v(C \setminus e)=
    [t^i] \bigl( \sum_{a\ge0}w_a(t)S_a(C/e,t)- \sum_{b\ge1}c_b(v)S_b^{\mathcal{T}}(C/e,t) \bigl), 
    \end{align*}
    where $w_a(t)= v_{a+1}(t)+(1+t)v_a(t)$. 
    Since $E(C/e) \in \mathcal{T},$ $c_b(v)\in \mathbb{Z}_{\ge 0}[t]$ and
    every term of $S_b^{\mathcal{T}}(C/e,t)$ has nonnegative coefficients,
    we can only remain the term of the second sum corresponding to the flat 
    $E(C/e)$ and ignore the other terms to get one upper bound as follows:
    \begin{align*}
       &[t^i] \bigl( \sum_{a\ge0}w_a(t)S_a(C/e,t)- 
        \sum_{\substack{b\ge 1\\
					 b\equiv d-1 (\mathrm{mod}\ 2)}}
                     c_b(v) p_{\frac{d-1-b}{2}}(C/e)
                     t^{\frac{d-1-b}{2}} \bigl) \\
    =\;&[t^i]\bigl(\sum_{a\ge 0}w_a(t)S_a(C/e,t) 
        - \sum_{b\in B_{d-1}} x_b p_{\frac{d-1-b}{2}}(C/e)t^i \bigl)
    \end{align*}
    where 
    \begin{align*}
    B_{d-1}=\{ b: 1\le b \le d-1, \;b\equiv d-1 \;(\mathrm{mod} \; 2),
    \; j_b = i- \frac{d-1-b}{2} \ge 0\}, \quad
    x_b=[t^{j_b}]c_b(v).
    \end{align*}
    Recall (\ref{eq:Sa-boundary}), we have
    \begin{align*}
    p_{\frac{d-1-b}{2}}(C/e) =
    [t^{\frac{d-1-b}{2}}]\bigl( \sum_{a=0}^{b-1}(-1)^{b-1-a}S_a(C/e,t) 
     \bigl).
    \end{align*}
    Therefore, we can rewrite the upper bound and get one inequality as follows:
    \begin{align*}
    \mathcal{F}_v(C)-\mathcal{F}_v(C \setminus e) \le [t^i]
    \bigl(\sum_{a\ge 0} v_a^{'}(t)S_a(C/e,t) \bigl)=
    \mathcal{F}_{v'}(C/e),
    \end{align*}
    where 
    \begin{align*}
    v_a^{'}(t)=w_a(t)-\sum_{b\in B_{d-1},\; a < b}(-1)^{b-1-a}x_bt^{j_b},\;
    a\ge0.
    \end{align*}
    Now we only need to check whether $c_a(v') \in \mathbb Z_{\geq0}[t]$ when $a\ge1$.
    For ease of calculation, we set 
    \begin{align*}
    z_a^{(b)}(t)=\begin{cases}
        (-1)^{b-1-a}, & 0 \le a <b, \\
        0, & a\ge b,
    \end{cases}
    \end{align*}
    then 
    \begin{equation}\label{eq:cz}
        c_a(z^{(b)})=\begin{cases}
        0, & 1\le a <b-1 \;\text{or}\; a> b,\\
        1, & a=b-1, \\
        t, & a=b.
    \end{cases}
    \end{equation}
    Making use of (\ref{eq:cz}), we can easily obtain
    \begin{align*}
    c_a(v')&=c_a(w)-\mathbf{1}_{\{a\in B_{d-1} \} }x_{a}t^{1+j_a} - 
    \mathbf{1}_{\{a+1\in B_{d-1}\}}x_{a+1}t^{j_{a+1}} \\
    &= (1+t)c_a(v) +c_{a+1}(v)- \mathbf{1}_{\{a\in B_{d-1} \} }x_{a}t^{1+j_a} -
    \mathbf{1}_{\{a+1\in B_{d-1}\}}x_{a+1}t^{j_{a+1}}.
    \end{align*}
    where 
    \begin{align*}
    w=(w_0(t),w_1(t),\dots), \quad
    \mathbf{1}_{\{s\in B_{d-1}\}} =\begin{cases}
        1, & s\in B_{d-1},\\
        0, & \text{otherwise}.
    \end{cases}
    \end{align*}
    Since $x_a=[t^{j_a}]c_a(v)$ and $x_{a+1}=[t^{j_{a+1}}]c_{a+1}(v)$, then $tc_a(v)$ contains term $x_at^{1+j_a}$ and $c_{a+1}(v)$ contains term $x_{a+1}t^{j_{a+1}}.$
    Therefore, for any $a\ge 1$, it follows from $c_a(v)\in \mathbb{Z}_{\ge 0}[t]$ that $c_a(v')\in \mathbb{Z}_{\ge 0}[t].$ Then we obtain the inequality 
    (\ref{con:cv}).

  For the uniform matroid $U_{d,n}$ with $n>d$, if $F$ is a proper
    flat of $U_{d,n}/e$, then $e$ is a coloop of
    $U_{d,n}|(F\cup\{e\})$, which means $F\notin \mathcal{T}.$
    Hence, the process that we only take flat $E(C/e)$ doesn't ignore any other term, which induces the equality holds.

\end{proof}

\subsection{Main inequality}
By Lemma \ref{lem:Ad-deletion} and  \ref{lem:Fv-deletion}, the functions $A_d$ and $\mathcal F_v$
satisfy similar deletion--contraction recurrences. 
Motivated by this observation, we study the relation between these two functions.

Fix $r$ and $i<\frac{r}{2}$, we define initial weight stage $v^{(r)}=(v_0^{(r)}(t),v_1^{(r)}(t),\dots)$
\begin{align*}
   v_a^{(r)}(t)=z_a^{(r-2i)}(t)=\begin{cases}
       (-1)^{r-2i-1-a}, &0\le a<r-2i,\\
       0, & a\ge r-2i.
   \end{cases}
\end{align*}
From (\ref{eq:Sa-boundary}), for any loopless matroid $N$ of rank $r$, we have
\begin{equation}\label{eq:Fv=p_i}
\mathcal{F}_{v^{(r)}}(N)=p_i(N).
\end{equation}
From (\ref{eq:cz}), we know $v^{(r)}$ satisfies $(\ref{con:cv})$.
By applying Lemma \ref{lem:Fv-deletion} $s$ times, we obtain a new weight stage $v^{(r-s)}$, where $1\le s \le r-1$.
For convenience, we set $F_s(N)=\mathcal{F}_{v^{(s)}}(N)$.
Thus, for simple matroid $C$ of rank $d\ge 2$ and $e$ is not coloop in $C$,
\begin{equation}\label{ineq:Fd}
    F_{d}(C)-F_d(C\backslash e) \le F_{d-1}(C/e),
\end{equation}
where the equality holds when $C=U_{d,n},$ $n>d$.
With (\ref{ineq:Fd}), we study the relation between $F_d(U_{d,n})$ and 
$A_d(U_{d,n}),$ which induces the following lemma:
\begin{lemma}\label{lem:uniform Fd=Ad}
    For any $1\le d \le r$ and every $n\ge d$,
    \begin{equation*}
        F_d(U_{d,n})= A_{d}(U_{d,n})
    \end{equation*}
    where $A_d(N)$ is defined in $(\ref{eq:Ad}).$
\end{lemma}
For ease of proof, we firstly prove one proposition:
\begin{proposition}\label{pro:Fd poly}
  For each $1\leq d\leq r$, $F_d(U_{d,n})$ is a polynomial
in $n$ of degree at most $d-1$ for $n\geq d$.
\end{proposition}
\begin{proof}
By \cite[Theorem~1.3]{GLXYZ21}, for $1\leq j<s/2$ and $n>s$,
we have
\begin{align*}
    p_j(U_{s,n})
=
\frac{1}{s-j}\binom{n}{j}
\sum_{h=0}^{n-s-1}
\binom{s-j+h}{s-2j-1}
\binom{j-1+h}{j-1}.
\end{align*}
The summand is a polynomial in $h$ of degree $s-j-2$,
by expanding it in the binomial basis and using
$\sum_{h=0}^{N-1}\binom{h}{k}=\binom{N}{k+1}$,
we see that the sum is a polynomial in $n$ of degree $s-j-1$.
Hence $p_j(U_{s,n})$ is a polynomial in $n$ of degree $s-1$.
The formula also holds for $n=s$, since both sides are zero.

By \cite[Theorem~3.3]{GX21}, for $0\leq j<s/2$ and $n>s$,
we have
\begin{align*}
    q_j(U_{s,n})
=
\frac{(n-s)(s-2j)}
{(n-s+j)(n-j)}
\binom{n}{s}\binom{s}{j}
=
\frac{s-2j}{j!(s-j)!}
\prod_{\substack{0\leq k\leq s\\
k\notin\{j,s-j\}}}(n-k).
\end{align*}
Since $Q_{U_{s,s}}(t)=1$, the product formula also holds
for $n=s$. Hence $q_j(U_{s,n})$ is a polynomial in $n$
of degree $s-1$ for $n\geq s$.
Then we know that, for each $s\geq1$ and $j\geq0$, $p_j(U_{s,n})$ and $q_j(U_{s,n})$ are polynomials
in $n$ of degree at most $s-1$.

Note that every proper flat of $U_{d,n}$ of rank $a$
has $a$ elements, and there are $\binom{n}{a}$
such flats. 
Thus, by \eqref{eq:Sa}, for $0\leq a<d$,
\begin{align*}
S_a(U_{d,n},t)
=
\binom{n}{a}Q_{U_{d-a,n-a}}(t)
+
\begin{cases}
p_{\frac{d-a}{2}}(U_{d,n})t^{\frac{d-a}{2}},
& d-a\text{ is even},\\
0, & d-a\text{ is odd}.
\end{cases}
\end{align*}
Since
\begin{align*}
\deg_n\left(\binom{n}{a}Q_{U_{d-a,n-a}}(t)\right)
\leq a+(d-a-1)=d-1,
\end{align*}
we obtain $\deg_n S_a(U_{d,n},t)\leq d-1$.
Moreover, $S_d(U_{d,n},t)=1$ and $S_a(U_{d,n},t)=0$
for $a>d$.

Finally, since $v^{(d)}$ has finite support and is independent
of $n$, it follows from
\begin{align*}
F_d(U_{d,n})
=
[t^i]\sum_{a\geq0}v_a^{(d)}(t)S_a(U_{d,n},t)
\end{align*}
that $F_d(U_{d,n})$ is a polynomial in $n$ of degree
at most $d-1$.
\end{proof}
We proceed to prove Lemma $\ref{lem:uniform Fd=Ad}$.
\begin{proof}[Proof of Lemma \ref{lem:uniform Fd=Ad}]
    Recall (\ref{eq:Ad}) and Lemma \ref{lem:h-vector},
    for fixed $r\geq3$ and $1\leq i<r/2$, we have 
    \begin{align*}
    A_d(U_{d,n})=\sum_{j=0}^{d-1}H_{j+r-d}h_j(U_{d,n})=
    \sum_{j=0}^{d-1}H_{j+r-d}\binom{n-d+j-1}{j},
    \end{align*}
    where each $H_{j+r-d}$ is independent of $n$
    when $r$ and $i$ are fixed.
    Therefore, we can see $A_d(U_{d,n})$ is a polynomial in $n$ with degree at most $d-1$.
    Define $\Delta_d(n) := F_d(U_{d,n})-A_d(U_{d,n})$.
    By Proposition \ref{pro:Fd poly}, $\Delta_d(n)$ is a polynomial in $n$ of degree at most $d-1$.
    We prove $\Delta_d(n)=0$ by descending induction for $d$.
    When $d=r$, from Proposition \ref{prop:uniform-h-expansion}, (\ref{eq:Ad})
    and (\ref{eq:Fv=p_i}), we have 
    \begin{align*}
    \Delta_r(n)=F_r(U_{r,n})-A_r(U_{r,n})=0, \; n\ge r
    \end{align*}
    Assume that the statement holds for $d=k$. When $n\geq k$, we have 
    \begin{align*}
    \Delta_k(n)=F_k(U_{k,n})-A_k(U_{k,n})=0.
    \end{align*}
    From (\ref{ineq:Fd}) and Lemma $\ref{lem:Ad-deletion}$,
    for $n\geq k$, we have
    \begin{align*}
        \Delta_{k-1}(n) &= F_{k-1}(U_{k-1,n}) -A_{k-1}(U_{k-1,n})\\
        &= F_k(U_{k,n+1})-F_k(U_{k,n})-A_k(U_{k,n+1})+A_k(U_{k,n})\\
        &= \Delta_k(n+1)-\Delta_k(n)=0.
    \end{align*}
   Since $\Delta_{k-1}(n)$ is a polynomial in $n$ with
    infinitely many roots, it is identically zero.
    In particular, $\Delta_{k-1}(k-1)=0$.
    Hence $\Delta_{k-1}(n)=0$ for all $n\geq k-1$.
    By descending induction, for any $ 1 \le d \le r$ and $n\ge d$, we have $\Delta_d(n)=0$.
    Therefore, we complete the proof.
\end{proof}

When the matroid is a uniform matroid, we can establish the equality between $F_d(U_{d,n})$ and $A_d(U_{d,n})$.
By Lemma $\ref{lem:h-vector}$ and (\ref{eq:Ad}), we know $A_d(N) \le A_d(U_{d,n})$. 
It follows that if we can establish one relation between $F_d(N)$
and $A_d(N)$ for any matroid $N$, then we can compare $p_i(N)$ with $p_i(U_{d,n})$.
We now prove that $F_d(N)\leq A_d(N)$.

\begin{proposition}\label{pro:Fd < = Ad}
    For any $1\le d\le r$ and loopless matroid $N$ of rank $d$, we have
    \begin{equation*}
        F_d(N) \le A_d(N)
    \end{equation*}
\end{proposition}

\begin{proof}
    We will prove it by using double induction on the rank $d$ and the size of the ground set. 
    When $d=1$, set $|E(N)|=m$, then $N=U_{1,m}$.
    By Lemma \ref{lem:uniform Fd=Ad}, we have $F_1(U_{1,m})=A_1(U_{1,m})$ for any $m\ge 1$. 
    
    Set $d\ge 2$, assume for any matroid $D$ of rank $d-1$, $F_{d-1}(D)\le A_{d-1}(D)$.
    If $|E(N)|=d$, then $N=U_{d,d}$. 
    By Lemma $\ref{lem:uniform Fd=Ad}$, we have $F_d(N)=A_d(N)$.
    Now assume for any matroid $N$ of rank $d$ with $|E(N)|<m$, we have 
    $F_d(N)\le A_d(N)$. When $|E(N)|=m>d$, we have the following two cases:

\noindent
\textbf{Case 1:}
 Matroid $N$ is not simple, 
    which means that $N$ has two distinct elements $e,f$ and they are parallel. By Lemma \ref{lem:Sa-boundary}, we have
    \begin{align*}
    F_d(N)=\mathcal{F}_{v^{(d)}}(N)=
    [t^i]\bigl(\sum_{a\ge0}v_a^{(d)}(t)S_a(N,t) \bigl)
    =[t^i]\bigl(\sum_{a\ge0}v_a^{(d)}(t)S_a(N\setminus e,t)\bigl)
    =F_d(N\setminus e).
    \end{align*}
    Since $|E(N\setminus e)|<m$, by the induction  hypothesis and Lemma
    \ref{lem:Ad-deletion}, we have
    \begin{align*}
    F_d(N)=F_d(N\setminus e)\le A_d(N\setminus e) \le A_d(N).
    \end{align*}
    
\noindent
\textbf{Case 2:}    
Matroid $N$ is simple and $|E(N)|=m>d$, we can choose an element $e\in E(N)$ that is not a coloop. 
Hence $N/e$ is a loopless matroid of rank $d-1$ and $N\setminus e$ is a loopless matroid of rank $d $ with $|E(N\setminus e)|=m-1$. By Lemma 
    \ref{lem:Fv-deletion} and induction assumption, we have
    \begin{align*}
    F_d(N) \le F_d(N\setminus e) +F_{d-1}(N/e)
    \le A_d(N\setminus e)+A_{d-1}(N/e) =A_d(N)
    \end{align*}
    where the last equation holds by Lemma \ref{lem:Ad-deletion}.

    From the above two cases, by the induction theorem, we complete the proof.
\end{proof}

Now we can prove the inequality $(\ref{KL})$ in Theorem \ref{thm1}.
\begin{proof}[Proof of the inequality $(\ref{KL})$]
    Fix $r\ge 3, 1\le i < \frac{r}{2}$ and take $d=r$ in Proposition \ref{pro:Fd < = Ad},
    combining the equation $(\ref{eq:Fv=p_i})$, we have $p_i(M)=F_r(M)\le A_r(M)$. By Lemma \ref{lem:h-vector} and equation $(\ref{eq:Ad})$ , we have
    \begin{align*}
    p_i(M) \le A_r(M)=\sum_{j=0}^{r-1}H_{j}h_j(M) \le 
    \sum_{j=0}^{r-1}H_jh_j(U_{r,n} )= p_i(U_{r,n})
    \end{align*}
   For $i=0$, we have $p_0(M)=p_0(U_{r,n})=1$.
   When $1\le r\le2$ the Kazhdan--Lusztig polynomial only has constant term. And $p_0(M)=p_0(U_{r,n})=1$. Therefore, we finish the discussion of all cases, proving the inequality (\ref{KL}).
\end{proof}

\section{Upper bounds for the coefficients of $Z$-polynomial}\label{S6}

Recall the definition of $Z$-polynomial written in (\ref{def:Z-polynomial}), we can easily find it is closely related to Kazhdan--Lusztig polynomial.
The upper bound in \eqref{Z} can be deduced from \eqref{KL}.
We first recall two facts.
\begin{fact}\label{fact: uniform-increase and flat number}
    Let $M$ be a matroid of size $n$ and rank $r$.
    \begin{enumerate}[\rm(i)]	
        \item Fix $s \ge 1$, $P_{U_{s,m_1}}(t) \preceq P_{U_{s,m_2}}(t)$ when $s\le m_1 \le m_2$.
        
        \item When $0\le k\le r$,
        there are at most $\binom{n}{k}$ rank-$k$ flats in $\mathcal{L}(M)$. 
    \end{enumerate}
\end{fact}
It is straightforward to see that (i) follows from Lemma \ref{lem:h-vector} and Proposition \ref{prop:uniform-h-expansion}.
(ii) follows from the fact that every rank $k$ flat
is the closure of an independent set of size $k$.
\begin{proof}[Proof of the inequality $(\ref{Z})$ ]
    Consider a proper flat $F\in \mathcal{L}(M)$ with $r_M(F)=k<r$,
    $M/F$ is loopless matroid of size $n-|F|$ and rank $r-k>0$.
    Therefore, by \eqref{KL} and Fact \ref{fact: uniform-increase and flat number}, we have
    \begin{equation}\label{ineq:M/F <= uniform matroid}
    P_{M/F}(t) \preceq P_{U_{r-k,n-|F|}}(t) \preceq 
    P_{U_{r-k,n-k}}(t).
    \end{equation}
    Recall $Z$-polynomial of $M$ in (\ref{def:Z-polynomial}), we can rewrite it by summing over rank:
    \begin{align*}
    Z_M(t) = t^r+\sum_{k=0}^{r-1} t^k
    \sum_{F\in \mathcal{L}(M),\; r_M(F)=k} P_{M/F}(t).
    \end{align*}
    By Fact \ref{fact: uniform-increase and flat number} and (\ref{ineq:M/F <= uniform matroid}), we obtain 
    \begin{align*} 
    Z_M(t) \preceq t^r+\sum_{k=0}^{r-1}\binom{n}{k}t^kP_{U_{r-k,n-k}}(t) = Z_{U_{r,n}}(t).
    \end{align*}
    At this point, we complete the proof of Theorem \ref{thm1}.
    
\end{proof}

\section*{Acknowledgments.}
This work is supported by the Fundamental Research Funds for the Central Universities.

\section*{AI disclosure.}
This result was obtained through many discussions with ChatGPT. 
We have verified the proof, restructured the presentation, and written the paper.
We take full responsibility for the content of the article.
\bibliographystyle{amsplain}
\bibliography{Myref}
\end{document}